\documentclass[11pt,reqno]{amsart}
\usepackage[T1]{fontenc}
\usepackage{lmodern,amsmath,amssymb,mathtools}
\usepackage[hmargin=1.13in,vmargin=1.07in]{geometry}
\usepackage{xcolor}
\usepackage[colorlinks=true,linkcolor=blue!45!black,citecolor=blue!45!black,urlcolor=blue!45!black,pdftitle={Torsion of abelian varieties over random algebraic extensions and the Geyer--Jarden conjecture},pdfauthor={Xuyang Chen},pdfsubject={Research paper on the Geyer--Jarden conjecture}]{hyperref}
\newtheorem{theorem}{Theorem}[section]
\newtheorem{lemma}[theorem]{Lemma}
\newtheorem{proposition}[theorem]{Proposition}

\newtheorem*{gjconjecture}{Geyer--Jarden conjecture}
\theoremstyle{definition}

\theoremstyle{remark}
\newtheorem{remark}[theorem]{Remark}
\newcommand{\F}{\mathbb F}
\newcommand{\Q}{\mathbb Q}
\newcommand{\Z}{\mathbb Z}
\newcommand{\Zh}{\widehat{\mathbb Z}}
\newcommand{\Gm}{\mathbb G_m}
\newcommand{\GL}{\operatorname{GL}}
\newcommand{\Gal}{\operatorname{Gal}}
\newcommand{\Frob}{\operatorname{Frob}}
\newcommand{\ord}{\operatorname{ord}}
\newcommand{\rk}{\operatorname{rk}}
\newcommand{\ch}{\operatorname{ch}}
\newcommand{\Unip}{\operatorname{Unip}}
\newcommand{\Hcal}{\mathcal H}
\newcommand{\Scal}{\mathcal S}
\newcommand{\Tcal}{\mathcal T}
\newcommand{\Acal}{\mathcal A}
\newcommand{\abs}[1]{\lvert#1\rvert}
\title[The Geyer--Jarden conjecture]{Torsion of abelian varieties over random algebraic extensions and the Geyer--Jarden conjecture}
\author{Xuyang Chen}
\email{xuyangchen19@fudan.edu.cn}
\date{December 1, 2026}
\begin{document}
\begin{abstract}
We give arguments for both remaining positive-characteristic assertions of the Geyer--Jarden conjecture. For one random Galois automorphism, we use Frobenius at suitable reductions to finite fields to bound below the probability of fixing a nonzero point of prime order. Over a field with $Q$ elements, Frobenius raises coordinates to the $Q$-th power. For two random automorphisms, determinants on successive quotients of the torsion representation control the primes at which both automorphisms can fix the same nonzero point. Together with the previously known finiteness of torsion of prime-power order for each fixed prime and the results in characteristic zero, they give the full statement of Geyer--Jarden conjecture.
\end{abstract}
\maketitle
\section{Introduction and statement}
Let $K$ be a field finitely generated over its prime field, let $\bar K$ be an algebraic closure, and let $K^{\rm sep}$ be its separable closure inside $\bar K$. Write $G_K=\Gal(K^{\rm sep}/K)$ for the absolute Galois group of $K$. It identifies with $\operatorname{Aut}(\bar K/K)$, the group of automorphisms of $\bar K$ fixing $K$, by unique extension across purely inseparable algebraic extensions. For a profinite group $G$, an inverse limit of finite groups, let $\mu_G$ denote its normalized Haar measure, the translation-invariant probability measure. On a product of profinite groups we use the product of these measures. A Haar-null set has measure zero for the relevant measure. For $e\geq1$ and $\boldsymbol\sigma=(\sigma_1,\ldots,\sigma_e)\in G_K^e$, put
\[
 \bar K^{\boldsymbol{\sigma}}=\{x\in\bar K:\sigma_i(x)=x\text{ for }1\leq i\leq e\}.
\]
For an abelian variety $A$ over a field $L$, let $A[m]=\ker([m]\colon A\to A)$ be the group scheme killed by multiplication by a positive integer $m$, and write $A(L)[m]=A[m](L)$. For a prime $\ell$, the $\ell$-primary torsion subgroup is $A(L)[\ell^\infty]=\bigcup_{j\geq1}A(L)[\ell^j]$. Write $A(L)_{\rm tor}$ for the subgroup of all points of finite order.

The Mordell--Weil theorem gives finite generation of $A(K)$, whereas over $\bar K$ there are points of every prime-to-characteristic order if $\dim A>0$. Geyer and Jarden studied the intermediate fields $\bar K^{\boldsymbol{\sigma}}$ and proved the elliptic-curve case in 1978 \cite[p.~259, Theorem~1.1]{GJ}. The fourth edition of \emph{Field Arithmetic} writes the fixed field as $\widetilde K(\boldsymbol{\sigma})$ and gives the simultaneous formulation \cite[p.~425, Conjecture~21.13.2]{FJ}. Hui and Zhou state the conjecture for a fixed abelian variety over $K$ \cite[Conjecture~1.1]{HZ}.

\begin{gjconjecture}[{\cite[p.~260]{GJ}}]
Let $K$ be finitely generated over its prime field and let $e\geq1$ be an integer. For Haar-almost every $\boldsymbol\sigma\in G_K^e$, the following assertions hold simultaneously for every positive-dimensional abelian variety $A$ over $\bar K^{\boldsymbol{\sigma}}$.
\begin{enumerate}
\item[(a)] If $e=1$, then $A(\bar K^{\boldsymbol{\sigma}})[\ell]\ne0$ for infinitely many primes $\ell$.
\item[(b)] If $e\geq2$, then $A(\bar K^{\boldsymbol{\sigma}})[\ell]\ne0$ for only finitely many primes $\ell$.
\item[(c)] For every prime $\ell$, the group $A(\bar K^{\boldsymbol{\sigma}})[\ell^\infty]$ is finite.
\end{enumerate}
\end{gjconjecture}

The conjunction of (b) and (c), labeled (d) in the book \cite{FJ}, asserts finiteness of the whole torsion subgroup for $e\geq2$. The dimension hypothesis is essential in (a). Remark 21.13.3 lists the known cases. Problems 36.2.13 and 36.2.14 in \cite[p.~796]{FJ} isolate the remaining assertions (a) and (b), respectively, for a fixed abelian variety over an infinite finitely generated field of positive characteristic.

For a prime $r$, let $\Z_r=\varprojlim_{j\geq1}\Z/r^j\Z$ be the ring of $r$-adic integers and $\Q_r$ its fraction field. The profinite completion of $\Z$ is $\Zh=\varprojlim_m\Z/m\Z=\prod_r\Z_r$, with the inverse limit over divisibility and the product over primes. If $a\in\Zh$, write $a_r\in\Z_r$ for its $r$-adic coordinate. For nonzero $a_r$ write $v_r(a_r)$ for its $r$-adic valuation, the largest integer $i\geq0$ with $a_r\in r^i\Z_r$. For a positive integer $m$, the notation $m\mid a$ means $a\in m\Zh$, and congruences modulo $m$ mean equality in $\Zh/m\Zh$. When $m\mid a$ the quotient $a/m$ is the unique element of $\Zh$ whose product with $m$ is $a$.

For a prime $\ell$ distinct from $p=\operatorname{char}K$, the Tate module of an abelian variety $A/K$ is
\[
 T_\ell A=\varprojlim_{j\geq1} A[\ell^j](\bar K),
\]
with transition maps given by multiplication by $\ell$. The absolute Galois group acts on $T_\ell A$ through its action on the torsion points. Its image on the vector space $T_\ell A\otimes_{\Z_\ell}\Q_\ell$ is the rational $\ell$-adic Galois image. The \emph{arithmetic algebraic monodromy group} is the Zariski closure of this image, meaning the smallest algebraic subgroup over $\Q_\ell$ containing it.

For (c) in general and (b) in characteristic zero, we use the results of Jacobson and Jarden \cite{JJ01}. The finite-field case was known earlier \cite[Proposition~4.2]{JJ84}. Zywina proved (a) over number fields \cite{Zy}, and we use Jarden and Petersen's extension of this result to every finitely generated field of characteristic zero \cite{JP}. Arias-de-Reyna, Gajda and Petersen proved the assertions when, for all sufficiently large $\ell$, the image on $A[\ell](\bar K)$ contains the full symplectic group, the group preserving a nondegenerate alternating form \cite{AGP}. Write $\operatorname{End}_K(A)$ for the ring of endomorphisms of the abelian variety defined over $K$. In November 2026, Hui and Zhou proved a further case of (a) assuming $\operatorname{End}_K(A)=\Z$, so that every such endomorphism is an integer multiplication, and connected arithmetic algebraic monodromy \cite{HZ}. Baril Boudreau and Petersen obtained a case of (b) for $e\geq3$ under their hypothesis (H), which requires the Lie algebra of the compact $\ell$-adic Galois image to contain all scalar matrices for every $\ell\ne p$. This Lie algebra is the tangent space at the identity of the image as an $\ell$-adic Lie group \cite{BP}. For (a) and (b) in positive characteristic, our treatment here is independent of these three partial results.

\begin{theorem}\label{main}
Let $K$ be a finitely generated field. For every $e\geq1$, outside a Haar-null subset of $G_K^e$, every positive-dimensional abelian variety over $\bar K^{\boldsymbol{\sigma}}$ satisfies (a), (b), and (c) above, in their respective ranges. In particular, the torsion subgroup is infinite for $e=1$ and finite for $e\geq2$.
\end{theorem}
The new arguments treat varieties over $K$ in positive characteristic. For (a), we condition on the fibers of the quotient constructed in Section~\ref{inputs}, on which the actions on points of order $\ell$ are independent as $\ell$ varies. For almost every fiber, we choose a Frobenius at a closed point such that a power with exponent in $\Zh$, defined by continuity from integer powers, belongs to that fiber. Here Frobenius comes from the map $z\mapsto z^Q$ on the algebraic closure of a residue field of cardinality $Q$. The choice maximizes the rank of the group generated by its eigenvalues modulo roots of unity. At suitable primes, counting commuting matrices whose eigenvalues are all one gives a lower probability bound $c/\ell$, for a constant $c>0$, of fixing a nonzero point of order $\ell$. The reciprocal sum over these primes diverges. See Sections~\ref{countlower}--\ref{lowerproof}.

For (b), Sections~\ref{power}--\ref{upperproof} relate the same positive power of each of two matrices acting on $A[\ell](\bar K)$ to powers of the matrix of one fixed Frobenius. A common fixed vector survives in the same quotient of two consecutive spaces in a fixed chain of invariant subspaces. The determinant estimates give summable probability bounds except when both determinants on that quotient are one. In that case, the order of the associated Frobenius determinant divides two elements of $\Zh$ determined by the two automorphisms. The ideal they generate is almost surely $D\Zh$ for a positive integer $D$, which forces the common exceptional primes to lie in a finite set. Section~\ref{descent} descends each variety over the fixed field to a finite extension of $K$ and uses countability to prove Theorem~\ref{main}.

\section{Geometric Galois representations and their integral models}\label{inputs}
For a prime power $q$, write $\F_q$ for the finite field of cardinality $q$. Assume that $K$ is an infinite field of characteristic $p>0$, finitely generated over its prime field $\F_p$. The exact field of constants $k=K\cap\overline{\F}_p$, the elements algebraic over $\F_p$ in $K$, is a finite field $\F_q$. Fix a positive-dimensional abelian variety $A/K$. Choose a smooth geometrically connected integral affine variety $X/k$ of positive dimension with function field $K$. After replacing it by a nonempty open subvariety, $A/K$ extends to an abelian scheme $\Acal/X$, a smooth proper group scheme with abelian-variety fibers. Write $\bar k$ for the algebraic closure of $k$ in $\bar K$ and $X_{\bar k}=X\times_k\bar k$ for the base change of $X$. Choose compatible geometric base points, which are maps from spectra of algebraically closed fields. The étale fundamental group $\Gamma=\pi_1(X)$ classifies finite étale covers of $X$ by its actions on their geometric fibers. Write $\Gamma_g=\pi_1(X_{\bar k})$ for the geometric subgroup. Let $\deg\colon\Gamma\to\Zh$ be the map to $\Gal(\bar k/k)$ induced by $X\to\operatorname{Spec}k$, using the identification that sends $z\mapsto z^q$ to $1$. This gives the exact sequence
\begin{equation}\label{degree}
 1\longrightarrow\Gamma_g\longrightarrow\Gamma\xrightarrow{\deg}\Zh\longrightarrow1.
\end{equation}
For a closed point $x$ with residue field $\kappa(x)$, write $\Frob_x$ for a representative of the conjugacy class in $\Gamma$ coming from the arithmetic Frobenius $z\mapsto z^{|\kappa(x)|}$ in $\Gal(\overline{\kappa(x)}/\kappa(x))$. In particular $\deg(\Frob_x)=[\kappa(x):k]$. The natural map $G_K\to\Gamma$ is surjective, since $X$ is normal and integral. It sends normalized Haar measure to normalized Haar measure.

For an element $g$ of a profinite group, $\langle g\rangle$ is the subgroup of its integer powers. The topological closure of this subgroup is procyclic, meaning it is topologically generated by one element. For $b\in\Zh$, the profinite power $g^b$ is the image of $b$ under the continuous homomorphism $\Zh\to\overline{\langle g\rangle}$ taking $1$ to $g$. For a finite group this is exponentiation with $b$ read modulo the order of $g$.

Put $n=2\dim A>0$. We call each prime $\ell\ne p$ a coefficient prime. At such a prime $T_\ell A$ is a free $\Z_\ell$-module of rank $n$. A $\Z_\ell$-lattice in a $\Q_\ell$-vector space is a finite free $\Z_\ell$-submodule spanning that space. It is stable for a group action if the group preserves it. The Tate module is such a lattice in $T_\ell A\otimes_{\Z_\ell}\Q_\ell$. Its reduction $V_\ell=T_\ell A/\ell T_\ell A$ identifies with $A[\ell](\bar K)$, since the group schemes in question are finite étale. Write $\GL(M)$ for the general linear group scheme of a finite free module $M$. Its points over an algebra over the ground ring are invertible linear maps of the base-changed module. A faithful algebraic representation identifies the group with a closed subgroup of a general linear group. We use $\GL_n$ for the general linear group of a free module of rank $n$, and $I$ for the identity linear map on the indicated space. For a ring $R$, the group of its units is denoted by $R^\times$. The integral representation and its reduction modulo $\ell$, called the residual representation, are
\[
 \rho_\ell:\Gamma\to\GL(T_\ell A)(\Z_\ell),\qquad
 \bar\rho_\ell:\Gamma\to\GL(V_\ell)(\F_\ell).
\]
We use the covariant action, where a Galois automorphism acts on each torsion point by applying the automorphism to its coordinates. The eigenvalues of arithmetic Frobenius at $x$ are algebraic integers $\alpha_i$ with all complex absolute values $\sqrt{\abs{\kappa(x)}}$. They are units at every finite place not above $p$. The characteristic polynomial is independent of $\ell$, and Frobenius is semisimple, meaning diagonalizable over an algebraic closure of the coefficient field. These are the standard Frobenius theorems for abelian varieties over finite fields \cite{Mum,Tate}. A nonzero representation is irreducible if it has no proper nonzero invariant subspace. The rational representations are semisimple, meaning direct sums of irreducible representations, by the Tate-module semisimplicity theorem in positive characteristic (see \cite[Introduction and \S1]{Zar}, including characteristic two). They form a pure rational compatible system: this means the characteristic polynomials of Frobenius are rational and independent of the coefficient prime, and all eigenvalues at $x$ have the indicated absolute value. This is also a consequence of smooth proper base change and the Weil conjectures.

For an algebraic group $G$, write $G^\circ$ for its identity component, the connected component containing the identity, and $G/G^\circ$ for its group of components. Write $G^{\mathrm{der}}$ for its algebraic derived group, the smallest closed normal algebraic subgroup with commutative quotient. For smooth algebraic groups this is the closed algebraic subgroup generated over an algebraic closure by the commutators $ghg^{-1}h^{-1}$. Let $G_\ell$ and $G_\ell^g$ be the Zariski closures over $\Q_\ell$ of $\rho_\ell(\Gamma)$ and $\rho_\ell(\Gamma_g)$ on $T_\ell A\otimes_{\Z_\ell}\Q_\ell$, respectively. These are the arithmetic and geometric algebraic monodromy groups. Put $H_\ell=(G_\ell^g)^\circ$.

A matrix is unipotent if all its eigenvalues are one. A unipotent algebraic group embeds over an algebraic closure in the group of upper triangular matrices with diagonal entries one. A connected reductive group is a smooth connected affine algebraic group with no nontrivial smooth connected normal unipotent subgroup over an algebraic closure. It is semisimple if its center is finite. A torus is a group isomorphic over an algebraic closure to a product of copies of the multiplicative group $\Gm$. It is split if this isomorphism exists over the ground field. A maximal torus of $G$ is a torus maximal among tori after extension to an algebraic closure. The rank $\rk G$ of a connected reductive group is the dimension of a maximal torus. The group is split if it has a split maximal torus.

A character is an algebraic group homomorphism to $\Gm$. For a torus $T$ over an algebraically closed field, $X^*(T)=\operatorname{Hom}(T,\Gm)$ is its character lattice and $X_*(T)=\operatorname{Hom}(\Gm,T)$ is its cocharacter lattice. We write these lattices additively, so the character $m\chi$ is the $m$-th power of $\chi$ and the zero character is the constant character one. A character $\chi$ and a cocharacter $\lambda$ pair to the integer $m$ such that $(\chi\circ\lambda)(z)=z^m$. A weight of a torus action on a vector space is a character $\chi$ for which the space of vectors satisfying $tv=\chi(t)v$ for all $t\in T$ is nonzero. This space is its weight space.

For a maximal torus $T$ of a connected reductive group $G$, the roots are the nontrivial weights for conjugation on $\operatorname{Lie}(G)$, the tangent space of $G$ at the identity. For each root $\alpha$, the root subgroup $U_\alpha$ is the one-dimensional additive subgroup on which $T$ acts by $\alpha$ and whose tangent space is the corresponding weight space. Let $\operatorname{SL}_2$ be the group of determinant-one $2$-by-$2$ matrices. The coroot $\alpha^\vee\in X_*(T)$ is the image of $z\mapsto\operatorname{diag}(z,z^{-1})$ under the homomorphism $\operatorname{SL}_2\to G$ associated to $\alpha$, which maps the upper and lower unipotent subgroups onto $U_\alpha$ and $U_{-\alpha}$, respectively. The root datum consists of $X^*(T),X_*(T)$, the paired sets of roots and coroots, and the lattice pairing. See \cite[\S4.2 and Definition~5.1.1]{Conrad}.

For a scheme over $\Z_\ell$, the generic and special fibers are its base changes to $\Q_\ell$ and $\F_\ell$. The schematic closure of a subgroup of the generic fiber in $\GL(T_\ell A)$ is cut out by the integral regular functions that vanish on that subgroup. A semisimple group scheme is a smooth affine group scheme whose fibers over algebraically closed fields are connected semisimple groups. The degree of an affine variety in a given embedding is the degree of its projective closure, measured by intersection with a general linear space of complementary dimension, counting multiplicities. The cumulative degree of an algebraic set is the sum of the degrees of its geometric irreducible components, its irreducible components over an algebraic closure. A matrix $t$ normalizes a subgroup $G$ when $tGt^{-1}=G$.

\begin{proposition}[Geometric input]\label{geom}
There exists a closed normal subgroup $N$ of $\Gamma$, of finite index in $\Gamma_g$, such that:
\begin{enumerate}
\item $G_\ell^\circ$ is reductive, $H_\ell=(G_\ell^\circ)^{\mathrm{der}}$ is semisimple, and $\rho_\ell(N)$ is Zariski dense in $H_\ell$ for every $\ell\ne p$.
\item For every sufficiently large $\ell$, the schematic closure $\Hcal_\ell$ of $H_\ell$ in $\GL(T_\ell A)$ is a smooth semisimple group scheme over $\Z_\ell$. Denote its special fiber by $\mathsf H_\ell$ and put $J_\ell=\bar\rho_\ell(N)$. For an algebraic group $D/\F_\ell$, let $D(\F_\ell)^+$ be the subgroup generated by elements of order $\ell$ in $D(\F_\ell)$. Then
\begin{equation}\label{plus}
 \mathsf H_\ell(\F_\ell)^+\subseteq J_\ell\subseteq\mathsf H_\ell(\F_\ell).
\end{equation}
The index of the left subgroup in the right subgroup is bounded independently of $\ell$.
\item The images $J_\ell$ are independent outside finitely many primes, that is, the map $N\to\prod_{\ell}J_\ell$ is surjective after omitting those primes.
\item Over algebraically closed coefficient fields of characteristic zero the groups $H_\ell$ with their given faithful $n$-dimensional representations are all isomorphic by base change from one fixed split group with a representation over a number field. In particular their ranks are equal. The root data and torus weights of the special fibers agree with those of the generic fibers.
\item In the embedding $\GL_n\subset\mathbb A^{n^2+1}$ defined by $z\det B=1$ (where $B$ denotes the matrix and $z$ an inverse-determinant coordinate), the degrees of the special fibers $\mathsf H_\ell$ are uniformly bounded. All residual arithmetic matrices normalize $\mathsf H_\ell$.
\end{enumerate}
\end{proposition}
\begin{proof}
The identity $H_\ell=(G_\ell^\circ)^{\mathrm{der}}$ is \cite[Lemma~3.9]{BGP}. Simultaneous geometric connectedness follows from \cite[Fact~3.3]{CHT} applied to the cohomology of the abelian scheme. The first étale cohomology of the geometric fiber with $\Q_\ell$-coefficients is dual to the rational Tate module, so connectedness passes to the Tate-module image. This gives an open subgroup $N_{\rm conn}\subseteq\Gamma_g$ on which all the geometric closures are connected. Almost independence on $\Gamma_g$ is \cite[Theorem~3.34]{BGP}. It gives an open subgroup $N_{\rm ind}\subseteq\Gamma_g$ whose image under the product of the $\ell$-adic representations is the product of its individual images.

Put $N_0=N_{\rm conn}\cap N_{\rm ind}$. Since $\Gamma_g$ has the subspace topology from $\Gamma$, an identity neighborhood in $\Gamma$ meets $\Gamma_g$ inside $N_0$. Choose an open normal subgroup $U$ of $\Gamma$ in this neighborhood and set $N=U\cap\Gamma_g$. This is an open subgroup of $\Gamma_g$ and is normal in $\Gamma$. Its image has finite index in the image of $N_{\rm ind}$ and is closed by compactness. A closed subgroup of finite index in a profinite group is open. A basic product neighborhood of the identity contained in this image of $N$ contains the full product of the factors outside a finite set of primes. Projection to those factors gives the asserted independence, also after reduction modulo $\ell$. For the Zariski closures, a finite-index subgroup of a Zariski-dense subgroup of a connected algebraic group is still Zariski dense. Indeed, the larger closure is a finite union of translates of the smaller closure, and the connected algebraic group is irreducible. This proves the claimed Zariski density in $H_\ell$ for all $\ell\ne p$.

Let $Y\to X$ be the connected finite étale Galois cover corresponding to $U$, with a lift of the geometric base point. For such a cover, its automorphisms over the base are called deck transformations. In each geometric fiber, exactly one deck transformation sends a given point to any other given point. It is smooth, affine and integral. Write $k_Y$ for the algebraic closure of $k$ in the function field of $Y$. The elements of $k_Y$ are regular on $Y$ because they are integral over $k$ and $Y$ is normal. Thus $Y$ is a variety over the finite field $k_Y$. This variety is geometrically integral because $k_Y$ is perfect and algebraically closed in its function field. Choose the embedding $k_Y\hookrightarrow\bar k$ specified by the base point. The image of $\pi_1(Y\times_{k_Y}\bar k)$ in $\pi_1(Y)=U$ is the kernel of $U\to\Gal(\bar k/k_Y)$. Since $\Gal(\bar k/k_Y)$ is a subgroup of $\Gal(\bar k/k)$, this kernel is $U\cap\Gamma_g=N$.

Apply \cite[Theorems~1.1(c) and~7.3(a)]{BGP} to the rational compatible system on $Y/k_Y$ with the Tate lattices as stable lattices. The connected geometric closure is $H_\ell$, so its schematic closure $\Hcal_\ell$ is smooth semisimple for all sufficiently large $\ell$. The same smooth semisimple model for these cohomological representations is obtained in \cite[Theorem~7.3 and Corollary~7.5, \textup{(7.5.4)}]{CHT}.

For the plus subgroup in \eqref{plus}, apply \cite[Fact~3.4]{CHT} to the abelian scheme over $Y\times_{k_Y}\bar k$. There is a connected finite étale geometric cover $Z\to Y\times_{k_Y}\bar k$ on which the residual cohomology image is generated by elements of order $\ell$ for all sufficiently large $\ell$. Restriction to first cohomology and dualization give the same generation property on $V_\ell$. To descend the cover, write $\overline R$ for the coordinate ring of $Y\times_{k_Y}\bar k$ and write $B$ for the finite étale $\overline R$-algebra defining $Z$. As a module, $B$ is the image of an idempotent matrix on a finite free $\overline R$-module. Its multiplication and unit, and a $B\otimes_{\overline R}B$-linear section of the multiplication map $B\otimes_{\overline R}B\to B$, can be specified on finite generating sets. All coefficients and relations in these data are defined over the coordinate ring of $Y\times_{k_Y}k'$ for some finite extension $k'/k_Y$. They give a finite projective separable algebra there, hence a finite étale cover with geometric base change $Z$.

The resulting variety $Z_0/k'$ is geometrically connected, and its map to $Y\times_{k_Y}k'$ followed by the constant-field projection is finite étale over $Y$. After choosing a compatible base point, the geometric fundamental group of $Z_0/k'$ maps to the same open subgroup $N'\subseteq N$ as the cover $Z\to Y\times_{k_Y}\bar k$.

The closure of $\rho_\ell(N')$ is again $H_\ell$ for every $\ell\ne p$ by the same finite-index argument. Its schematic closure in the original Tate lattice and its special fiber are therefore still $\Hcal_\ell$ and $\mathsf H_\ell$. Write $J'_\ell=\bar\rho_\ell(N')$. For $\ell>n$ and $u\in J'_\ell$ of order $\ell$, the associated one-parameter subgroup is the image of the homomorphism from the additive group $\mathbb G_a$ given by
\[
 s\longmapsto \sum_{i=0}^{n-1}\binom{s}{i}(u-I)^i,
 \qquad
 \binom{s}{i}=\frac{s(s-1)\cdots(s-i+1)}{i!},\qquad \binom{s}{0}=1.
\]
The sum is finite because $(u-I)^n=0$, and every denominator is invertible in $\F_\ell$. The Nori envelope of $J'_\ell$ is the closed algebraic subgroup generated by these images. Since $J'_\ell$ is generated by elements of order $\ell$, \cite[Theorem~7.3(a) and Remark~5.15]{BGP} identify $\mathsf H_\ell$ with this envelope for all sufficiently large $\ell$. Nori's theorem gives $\mathsf H_\ell(\F_\ell)^+=(J'_\ell)^+=J'_\ell$ for all sufficiently large $\ell$. For this equality see \cite[Theorem~B]{Nori} and \cite[Lemma~7.1, \textup{(7.1.1)}]{CHT}. This proves the first inclusion of \eqref{plus} because $N'\subseteq N$. The second follows from the definition of schematic closure.

A central isogeny of connected algebraic groups is a surjective homomorphism with finite central kernel. A semisimple group is algebraically simply connected if every central isogeny onto it from a connected semisimple group is an isomorphism. The simply connected covering isogeny of $\mathsf H_\ell$, which is a central isogeny onto it from such a simply connected group, has rational image $\mathsf H_\ell(\F_\ell)^+$ \cite[Theorems~12.4 and~12.6]{Stein}. Write $Z_\ell$ for its finite central kernel. At primes not dividing its order, the quotient of $\mathsf H_\ell(\F_\ell)$ by the image of the covering on rational points injects into $H^1(\F_\ell,Z_\ell)$, the first continuous Galois cohomology with coefficients in $Z_\ell(\overline{\F}_\ell)$. This group consists of continuous cocycles modulo coboundaries. In additive notation for $Z_\ell(\overline{\F}_\ell)$, a cocycle is a continuous map $c$ from $\Gal(\overline{\F}_\ell/\F_\ell)$ to $Z_\ell(\overline{\F}_\ell)$ satisfying $c(gh)=c(g)+g c(h)$. A coboundary has the form $c(g)=gz-z$ for a fixed $z\in Z_\ell(\overline{\F}_\ell)$. A continuous cocycle is determined by its value at the arithmetic Frobenius, which topologically generates the Galois group. Thus $\abs{H^1(\F_\ell,Z_\ell)}\leq\abs{Z_\ell(\overline{\F}_\ell)}$. There are finitely many root systems and central quotients of semisimple groups of rank at most $n$, so the orders and indices are uniformly bounded.

The common representation in characteristic zero follows from \cite[Theorem~3.25, equations \textup{(3.4)} and \textup{(3.5)} in the arXiv version]{BGP}, which identify the connected geometric group and its representation, respectively, by base change from the derived group of a single split reductive group with its representation. This is a form of Chin's independence theorem \cite[Theorems~1.4 and~1.6]{Chin}. A semisimple group scheme over $\Z_\ell$ has locally constant root datum. After an étale extension splitting a maximal torus, the base-changed Tate lattice decomposes into weight summands. The rank and character of each summand are the same in both fibers.

For the degree assertion, take the schematic closure of $H_\ell$ in $\mathbb P^{n^2+1}_{\Z_\ell}$ using the indicated affine embedding. It restricts to $\Hcal_\ell$ on the affine chart. The projective closure is flat over the discrete valuation ring because its structure sheaf is torsion-free over that ring. Flatness of the projective closure gives the same degree in both fibers. The special group is a geometrically irreducible open subset of the special projective fiber of the same dimension, so its degree is at most the degree of that fiber. In characteristic zero the degrees are equal for all primes because the common representation identifies the embeddings over the algebraically closed coefficient fields by linear conjugation on the matrix coordinates, leaving $z$ unchanged. Finally, $H_\ell$ is normalized by the arithmetic image, and conjugation by an integral invertible matrix preserves schematic closure. This proves normalization on the special fiber.
\end{proof}

In the sequel, except where otherwise stated, we discard one finite set of primes so that Proposition~\ref{geom} applies. We refer to the remaining coefficient primes as retained primes. Discarding finitely many primes does not affect either desired assertion. Put $P=\Gamma/N$, called the arithmetic quotient, and $C=\Gamma_g/N$. The latter is finite and the degree map induces the sequence
\begin{equation}\label{P}
 1\longrightarrow C\longrightarrow P\xrightarrow{\deg}\Zh\longrightarrow1.
\end{equation} If $u\in P$, the fiber above it has the translated normalized Haar measure of $N$. Integration over $P$ recovers Haar measure on $\Gamma$ (the quotient integration formula). In particular the conditional image at $\ell$ is uniform on $t_\ell J_\ell$, where $t_\ell$ is the residual image of any lift of $u$. The conditional probabilities of residual events are locally constant on $P$. For two independent elements of $\Gamma$, the conditional distributions in their respective fibers are independent. For one element, the residual coordinates at distinct primes are independent on each fiber by Proposition~\ref{geom}(3).

In estimates, $E=O(B)$ or $E\ll B$ for $B\geq0$ means $|E|\leq cB$ for a positive constant $c$ independent of the indicated varying parameters. For nonnegative $E$ and $B$, the notation $E\gg B$ means $B\ll E$.

\section{A lower bound for the number of matrices with a fixed vector}\label{countlower}
Let $D$ be a connected semisimple matrix group over an algebraically closed field. A Borel subgroup is a maximal connected solvable subgroup. If a Borel subgroup $B$ contains a maximal torus $T$, the roots occurring in $\operatorname{Lie}(B)$ are the positive roots. Those that are not sums of two positive roots are the simple roots. A based root datum is a root datum together with this set of simple roots. Its automorphisms act faithfully on the simple roots for a semisimple group, because the simple roots span the rational character space $X^*(T)\otimes_\Z\Q$.

For a matrix $t$ normalizing $D$, let $C_D(t)$ be the centralizer, the subgroup of $D$ commuting with $t$. We use $C_D(S)$ for the subgroup commuting with every element of a subgroup $S$. For group schemes these are the closed subgroups defined by the commutation equations. If $t$ normalizes $T$, let $T^t$ be the subgroup of $T$ fixed by conjugation by $t$. The normalizer $N_D(T)$ consists of the elements of $D$ that conjugate $T$ to itself, and the Weyl group is the finite quotient $N_D(T)/T$.

Suppose that a semisimple matrix $t$ normalizes $D$. The algebraic normalizer of $D$ in the general linear group is a closed linear algebraic group in which $D$ is normal. Steinberg's theorem gives a pair $T\subset B$ both preserved by conjugation by $t$, called a $t$-stable pair \cite[Theorem~7.5]{Stein}. An element or automorphism stabilizing such a pair is called quasi-semisimple. If $t$ has finite order, the product $D\langle t\rangle$ of $D$ and the cyclic group generated by $t$ is an algebraic group with identity component $D$. In particular this applies to the semisimple matrices over finite fields below, whose orders are prime to the coefficient characteristic.

To obtain an ambient group also for $t$ of infinite order, fix a pinning of $D$. It consists of a Borel subgroup, a maximal torus in it, and for each simple root a chosen isomorphism from the additive group to its root subgroup. For $h\in D$, write $\operatorname{Int}(h)$ for the inner automorphism $g\mapsto hgh^{-1}$. The outer automorphism class of an automorphism is its class modulo the inner automorphisms. The adjoint group $D/Z(D)$, where $Z(D)$ is the center of $D$, acts by inner automorphisms. The automorphisms preserving the pinning represent the automorphisms of the based root datum. Thus conjugation by $t$ on $D$ can be written as $\operatorname{Int}(h)\circ\theta$ with $h\in D$ and $\theta$ preserving the pinning, by \cite[Theorem~7.1.9\textup{(3)}]{Conrad}. Here $\theta$ has finite order because it acts faithfully on the simple roots. In the semidirect product $D\rtimes\langle\theta\rangle$, with $\langle\theta\rangle$ acting on $D$ by its powers, the element $(h,\theta)$ induces the same action of conjugation on $D$ as $t$. It stabilizes the pair $T\subset B$ above.

Apply \cite[Propositions~1.11, 1.12 and~1.14]{DM} to the quasi-semisimple element in the resulting ambient group. Its fixed group on $D$, namely $C_D(t)$, has reductive identity component and $(T^t)^\circ$ is a maximal torus of that component. The group of components of $C_D(t)$ is bounded in terms of the orders of the Weyl group and $T^t/(T^t)^\circ$. The rank of the connected fixed group is the dimension of the invariant subspace of $X_*(T)\otimes_\Z\Q$ under the action by conjugation of $t$. The action on the based root datum of a stable pair represents the outer automorphism class. The simple coroots, the coroots of the simple roots, form a basis over $\Q$ and are permuted by this action, so the rank is the number of their orbits. In particular it is positive when $D\ne1$.

\begin{lemma}\label{regular}
For a $t$-stable pair $T\subset B$ as above, put $S=(T^t)^\circ$. Then $C_D(S)=T$. Moreover, for each $s\in S$, the pair $T\subset B$ is $ts$-stable with the same action on $T$, and $S$ is a maximal torus in $C_D(ts)^\circ$.
\end{lemma}
\begin{proof}
The action by conjugation of $t$ on the character lattice of $T$ has finite order and preserves the positive roots. The average of any positive root along its orbit is a nonzero positive rational combination of simple roots. Hence the restriction of every root to the invariant cocharacter subspace, or equivalently to $S$, is nonzero. The root description of the centralizer of a torus gives $C_D(S)=T$. Multiplication by $s\in T$ does not change the action on $T$ or preservation of $B$, so the fixed-torus assertion for $ts$ follows from the preceding fixed-group theorem.
\end{proof}

\begin{lemma}[Counting in a coset]\label{lowercount}
Consider the special-fiber representations of Proposition~\ref{geom}, or faithful embeddings of semisimple groups with only finitely many possible root data and torus weight multisets. There are an integer $D_0>0$ and a constant $c_0>0$ with the following property for all sufficiently large primes $\ell$. Write $D=\mathsf H_\ell\ne1$, $J=D(\F_\ell)^+$, and let $t\in\GL_n(\F_\ell)$ be semisimple and normalize $D$. Suppose that for some $t$-stable pair $T\subset B$ over $\overline{\F}_\ell$, the torus $S=(T^t)^\circ$ is defined and split over $\F_\ell$. If every eigenvalue of $t$ is a $D_0$-th power in $\F_\ell^\times$, then
\begin{equation}\label{lower}
 \frac{\abs{\{h\in J:\det(I-th)=0\}}}{\abs J}\geq\frac{c_0}{\ell}.
\end{equation}
\end{lemma}
\begin{proof}
Conjugation by $t$ preserves the elements of order $\ell$ in $D(\F_\ell)$, so it normalizes $J$. Consequently $tJ$ is stable under conjugation by $J$.

Set $r=\dim S>0$. A character of a split torus is an integral monomial in its coordinates. A character is primitive if no integer greater than one divides it in the character lattice. Faithfulness gives a nonzero weight $\chi$ of $S$ on the given representation. Since $t$ commutes with $S$ and is diagonalizable over $\F_\ell$, there is a common eigenvector with character $\chi$ and $t$-eigenvalue $\lambda\in\F_\ell^\times$. Write $\chi=d_\chi\chi_0$ with $d_\chi>0$ an integer and $\chi_0$ primitive. To bound $d_\chi$, use a maximal torus and its weights for each of the possible representations. Only finitely many automorphisms of the based root datum occur. Restricting the weights to the corresponding connected fixed tori gives finitely many characters and hence finitely many possibilities for $d_\chi$. The same data apply after reduction. By the index bound in Proposition~\ref{geom} we can choose a uniform integer $e_0>0$ divisible by the orders of these finite quotients $D(\F_\ell)/J$. Write $S(\F_\ell)^{e_0}$ for the subgroup of $e_0$-th powers in $S(\F_\ell)$. It lies in $J$. Choose $D_0$ divisible by every $e_0d_\chi$. A primitive character of a split torus extends to a basis of the character lattice, so $\chi_0$ maps $S(\F_\ell)$ onto $\F_\ell^\times$. The assumption on $\lambda$ makes $\lambda^{-1}$ an $(e_0d_\chi)$-th power, so the equation $\chi(s)=\lambda^{-1}$ has a solution in $S(\F_\ell)^{e_0}$. The set $W$ of all such solutions satisfies
\begin{equation}\label{solutions}
 \abs W\geq \frac{(\ell-1)^{r-1}}{e_0^r},
\end{equation}
since $\abs{S(\F_\ell)^{e_0}}\geq(\ell-1)^r/e_0^r$ and the image of $\chi$ has at most $\ell-1$ elements. Each $a=ts$ with $s\in W$ is semisimple and has eigenvalue one.

There is a uniform bound for the number of elements of $tS$ in any one $D(\overline{\F}_\ell)$-conjugacy class. In fact, if $g(ts_1)g^{-1}=ts_2$, then $gSg^{-1}$ and $S$ are maximal tori of $C_D(ts_2)^\circ$. By modifying $g$ by an element of that connected centralizer we may assume $g$ normalizes $S$, hence normalizes $T$ by Lemma~\ref{regular}. There are at most $\abs{N_D(T)/T}$ choices of its Weyl-group class. Let $(1-t)T$ be the image of $v\mapsto v(tvt^{-1})^{-1}$ on $T$. Within a given Weyl-group class, two resulting elements of $tS$ differ by an element of $S\cap(1-t)T$. If $m$ is the order of $t$ on the character lattice of $T$, the product of the $m$ iterates of any element in $(1-t)T$ is one. Write $S[m]$ for the kernel of the $m$-th power map on $S$. Then $S\cap(1-t)T\subseteq S[m]$, which has at most $m^r$ geometric points. The orders $m$ and the Weyl-group orders are bounded by the root data. Consequently there is a constant $L_0$ such that $W$ yields at least $\abs W/L_0$ distinct geometric conjugacy classes, and therefore at least that many distinct $J$-conjugacy classes.

For a representative $a=ts$, the order of $a$ is prime to $\ell$ because $a$ is semisimple and its eigenvalues lie in multiplicative groups of finite extensions of $\F_\ell$. A group is of multiplicative type if it becomes a closed subgroup of a split torus over an algebraic closure. The constant group scheme of $\langle a\rangle$ is of this type. Over $\overline{\F}_\ell$ it is isomorphic to the group of $m$-th roots of unity for $m$ the order of $a$. Form the smooth semidirect product $D\rtimes\langle a\rangle$ using the conjugation action on $D$. The centralizer of $\langle a\rangle$ in this product is smooth by \cite[Lemma~2.2.4]{Conrad}. Its intersection with the open subgroup $D$ is $C_D(a)$, so $C_D(a)$ is smooth over $\F_\ell$. The fixed-group theorem above gives that $R=C_D(a)^\circ$ is connected reductive of rank $r$. Put $d_R=\dim R$.

Write $\Unip(R)(\F_\ell)$ for the set of unipotent elements of $R(\F_\ell)$. The finite reductive-group order formula and Steinberg's unipotent count give, for a constant $C_0$ independent of $a$ and $\ell$,
\[
 \abs{\Unip(R)(\F_\ell)}=\ell^{d_R-r},\qquad
 \abs{C_D(a)(\F_\ell)}\leq C_0\ell^{d_R}.
\]
For the second estimate, the connected group order is bounded by a constant times $\ell^{d_R}$, and the component-group bound follows from \cite[Propositions 1.12, 1.14]{DM}; the component group of $T^t$ has bounded order, since it is determined by one of finitely many finite-order lattice automorphisms. These estimates are uniform in $a$ and $\ell$ (see also \cite[\S\,15]{Stein}). For $\ell>n$, every nonidentity unipotent matrix in $\GL_n(\F_\ell)$ has order $\ell$, so all the counted unipotents belong to $J$. The multiplicative Jordan decomposition writes an invertible matrix uniquely as the product of a semisimple part and a unipotent part that commute. For each counted unipotent $v$, the product $av$ belongs to $tJ$, has semisimple part $a$, and has eigenvalue one. The $J$-conjugates of $a$ number $\abs J/\abs{C_J(a)}$, and each such conjugate admits the same number of commuting unipotents. Uniqueness of the Jordan decomposition ensures distinct matrices both within this count and across distinct semisimple classes. Each class therefore gives at least $\abs J/(C_0\ell^r)$ matrices. Combining with \eqref{solutions} proves \eqref{lower}, since $r\leq n$.
\end{proof}
\begin{remark}\label{sl2-unipotents}
In $\operatorname{SL}_2(\F_\ell)$, a matrix with eigenvalue one has both eigenvalues equal to one because its determinant is one, so it is unipotent. The only semisimple such matrix is the identity, whose algebraic centralizer has dimension three. A regular semisimple element has connected centralizer of dimension equal to the rank, which is one here. The number of regular semisimple elements with eigenvalue one is therefore zero. The unipotent count in the proof of Lemma~\ref{lowercount} gives $\ell^2$ matrices with eigenvalue one among the $\ell(\ell^2-1)$ elements of $\operatorname{SL}_2(\F_\ell)$. Their proportion $\ell/(\ell^2-1)$ is of order $1/\ell$.
\end{remark}

\section{Frobenius tori and the choice of a closed point}\label{frobtori}
For a semisimple matrix $f$ in characteristic zero let $F(f)$ be the identity component of the Zariski closure of its cyclic group $\langle f\rangle$. A semisimple matrix is diagonalizable over an algebraic closure, so $F(f)$ is a torus in the corresponding diagonal torus. When $f$ is a Frobenius matrix we call $F(f)$ its Frobenius torus. If the eigenvalues of $f$ are $\alpha_1,\ldots,\alpha_n$, counted with multiplicity, write $\alpha^b=\prod_i\alpha_i^{b_i}$ for $b=(b_1,\ldots,b_n)\in\Z^n$. The character $(z_i)\mapsto\prod_i z_i^{b_i}$ is trivial on $F(f)$ exactly when $\alpha^b$ is a root of unity, since this is equivalent to the character having finite image on the cyclic closure. The lattice of these character relations is saturated, meaning that the quotient of $\Z^n$ by this lattice is torsion-free. Hence the rank of the torus equals the rank of the group generated by the eigenvalues modulo roots of unity.

\begin{lemma}\label{finite}
Let $f$ range over Frobenius matrices of abelian varieties of dimension $g$ over finite fields of characteristic $p$. The lattices of character relations of their Frobenius tori in diagonal coordinates form a finite list up to permutation of the $2g$ coordinates. There is an integer $m_0$ depending only on $g$ such that $f^{m_0}\in F(f)$ for each such matrix.
\end{lemma}
\begin{proof}
Let $n=2g$, let $Q$ be the cardinality of the finite field, and let $L$ be the splitting field of the Frobenius polynomial with eigenvalues $\alpha_1,\ldots,\alpha_n$. We have $[L:\Q]\leq n!$. For each additive valuation $v$ at a place of $L$ over $p$, the Newton slopes are the normalized valuations $s_{vi}=v(\alpha_i)/v(Q)$. For the abelian variety $B/\F_Q$ in question, its $p$-divisible group is the system of group schemes $B[p^j]$ with their natural inclusions. Its height is $n$, meaning the coordinate algebra of $B[p^j]$ has dimension $p^{jn}$ over $\F_Q$. The Dieudonn\'e--Manin slope theorem gives $0\leq s_{vi}\leq1$ and says that the multiplicity of a slope $a/b$ in lowest terms is divisible by $b$. In particular each denominator is at most $n$ \cite{Dem}. There are only finitely many matrices $M=(s_{vi})$ because the number of rows is at most $n!$ and the entries lie in a fixed finite set.

For $b\in\Z^n$ we claim that $Mb=0$ if and only if $\alpha^b$ is a root of unity. One direction is immediate. In the other, $\alpha^b$ is an algebraic unit, since all eigenvalues are units away from $p$. Every conjugate has absolute value $Q^{\sum b_i/2}$. For $\beta\in L$, the field norm $N_{L/\Q}(\beta)$ is the product of $\tau(\beta)$ over embeddings $\tau\colon L\hookrightarrow\mathbb C$. Taking the absolute value of the norm of the unit $\alpha^b$ shows that $\sum b_i=0$. By Kronecker's theorem, an algebraic integer all of whose complex conjugates have absolute value one is a root of unity. The saturated relation lattice of $F(f)$ is precisely the kernel of $M$ in $\Z^n$. Finally take $m_0$ divisible by all $m$ with $\varphi(m)\leq n!$, where $\varphi(m)=\abs{(\Z/m\Z)^\times}$ is Euler's totient function. This kills every root of unity in $L$, and so $f^{m_0}$ satisfies the relations defining $F(f)$.
\end{proof}

Let $\mathfrak S_n$ be the symmetric group acting on $(\Gm)^n$ by permutation of coordinates. The finite quotient map to $(\Gm)^n/\mathfrak S_n$ records the coefficients of the monic polynomial whose roots are those coordinates. Write $\ch(f)$ for the characteristic polynomial of $f$, regarded as a point of this quotient. For each integer $R$, let $Z_R$ be the finite union of the images there of the diagonal subtori from Lemma~\ref{finite} of dimension strictly less than $R$. The set $Z_R$ is Zariski closed. The lemma gives
\begin{equation}\label{exception}
 \ch(f^{m_0})\notin Z_R\quad\Longrightarrow\quad \dim F(f)\geq R
\end{equation}
for any Frobenius matrix. Finiteness of the list of subtori ensures that the union is Zariski closed.

For $u\in P$ and a coefficient prime $\ell$, let $r_\ell(u)$ be the dimension of the invariant subspace of $X_*(T)\otimes_\Z\Q$ for the based-root-datum automorphism of $H_\ell$ induced by a lift of $u$. Here $T$ is a maximal torus used to describe the based root datum of $H_\ell$. The automorphism class is independent of the lift because $\rho_\ell(N)\subset H_\ell$ acts by inner automorphisms. Put
\[
 z_\ell=\dim(G_\ell^\circ/H_\ell),\qquad R_\ell(u)=z_\ell+r_\ell(u).
\]
The map from $P$ to outer automorphism classes is continuous because the action factors through the finite group of components of the algebraic normalizer. The fixed-group theorem identifies $r_\ell(u)$ with the rank of the connected centralizer in $H_\ell$ of any semisimple matrix in the algebraic $H_\ell$-coset of a lift. The equality $z_\ell+\rk H_\ell=\rk G_\ell^\circ\leq n$ bounds $R_\ell(u)$ by $n$.

\begin{lemma}\label{local}
Let $u\in P$ and let $\ell$ be a retained coefficient prime. If the $\ell$-adic coordinate $a_\ell$ of $a=\deg u$ is nonzero, there is a lift $w\in\Gamma$ of $u$ for which $\ch(\rho_\ell(w)^{m_0})\notin Z_{R_\ell(u)}$.
\end{lemma}
\begin{proof}
Choose a lift $w_0$ and let $t$ be the semisimple part of $\rho_\ell(w_0)$. We take Zariski closures over $\overline\Q_\ell$. The quotient $G_\ell/H_\ell$ has torus identity component, since $H_\ell=(G_\ell^\circ)^{\mathrm{der}}$. Every unipotent element of an algebraic group in characteristic zero belongs to its identity component. The unipotent part of $\rho_\ell(w_0)$ therefore maps to the identity and $tH_\ell=\rho_\ell(w_0)H_\ell$.

The image of $\Gamma$ in $(G_\ell/G_\ell^g)(\Q_\ell)$ factors through $\deg$ in \eqref{degree}. Write $C_\ell$ for the resulting compact procyclic image and $\tau_\ell$ for the image of $1\in\Zh$. The group $C_\ell$ is Zariski dense in $G_\ell/G_\ell^g$ because $\rho_\ell(\Gamma)$ is Zariski dense in $G_\ell$. In a faithful $\Q_\ell$-representation of $G_\ell/G_\ell^g$, the stabilizer of any $\Z_\ell$-lattice is open. By compactness, $C_\ell$ has a finite orbit on such a lattice. The sum of its translates is a $C_\ell$-stable lattice $\Lambda$. The kernel of reduction $\GL(\Lambda)(\Z_\ell)\to\GL(\Lambda/\ell\Lambda)(\F_\ell)$ is pro-$\ell$, meaning an inverse limit of finite groups of $\ell$-power order, by reduction modulo higher powers of $\ell$. Its intersection with $C_\ell$ is therefore an open pro-$\ell$ subgroup.

A procyclic group decomposes as the product of its pro-$r$ factors, obtained by taking the $r$-power-order factors of its finite cyclic quotients. The open pro-$\ell$ subgroup just found implies that the product of factors of $C_\ell$ away from $\ell$ is finite. The $\ell$-factor is finite cyclic or isomorphic to the additive group $\Z_\ell$. On the latter, exponentiation by $a$ corresponds to multiplication by $a_\ell\ne0$ and has open image. On the finite factors the image also has finite index. Thus $C_\ell^a=\{c^a:c\in C_\ell\}$ has finite index in $C_\ell$. It is the topological closure of $\langle\tau_\ell^a\rangle$ because the integers are dense in $\Zh$.

Polynomial equations define $\ell$-adically closed subsets, so $\langle\tau_\ell^a\rangle$ and $C_\ell^a$ have the same Zariski closure. The larger group $C_\ell$ is a finite union of translates of $C_\ell^a$, so the two Zariski closures have the same identity component. The image of $t$ in $G_\ell/G_\ell^g$ is $\tau_\ell^a$. Its cyclic subgroup therefore has a Zariski closure with identity component of dimension
\[
 \dim\bigl((G_\ell/G_\ell^g)^\circ\bigr)=\dim(G_\ell^\circ/H_\ell)=z_\ell.
\]
Here $G_\ell/H_\ell\to G_\ell/G_\ell^g$ has finite kernel $G_\ell^g/H_\ell$. The Zariski closure of the cyclic subgroup generated by $tH_\ell$ maps onto the corresponding closure in $G_\ell/G_\ell^g$, since the image of an algebraic subgroup under a group homomorphism is closed. The finite kernel gives the same dimension $z_\ell$ in $G_\ell/H_\ell$. Replacing $tH_\ell$ by its $m_0$-th power replaces its cyclic subgroup by one of finite index and preserves this dimension.

Choose a $t$-stable Borel--torus pair $T\subset B$ in $H_\ell$ and put $S=(T^t)^\circ$, of rank $r_\ell(u)$. The group generated algebraically by $t^{m_0}$ and $S$ has dimension at least $z_\ell+r_\ell(u)$, as its image in the quotient has dimension $z_\ell$ and its kernel contains $S$. The commuting semisimple matrices can be simultaneously diagonalized. If every element $ts$ with $s\in S$ had $\ch((ts)^{m_0})\in Z_{R_\ell(u)}$, then the irreducible coset $t^{m_0}S$ would be contained in a finite union of diagonal subtori of dimension less than $R_\ell(u)$ (including their coordinate permutations). Here we use surjectivity of the power map on a torus over an algebraically closed field. The coset must lie in one such subtorus, which would then contain both $t^{m_0}$ and $S$. This contradicts the dimension bound. The desired condition is therefore a nonempty Zariski-open subset of $tH_\ell$. The lifts $w_0N$ have Zariski-dense image in this coset, yielding $w$.
\end{proof}

\begin{lemma}\label{upperrank}
For a closed point $x$ and $f_\ell=\rho_\ell(\Frob_x)$ with $u_x=\Frob_x\bmod N$, one has $\dim F(f_\ell)\leq R_\ell(u_x)$.
\end{lemma}
\begin{proof}
The torus $F(f_\ell)$ lies in $G_\ell^\circ$ and commutes with $f_\ell$. Its image in $G_\ell^\circ/H_\ell$ has dimension at most $z_\ell$, and the connected component of its intersection with $H_\ell$ is a torus in $C_{H_\ell}(f_\ell)^\circ$ of dimension at most $r_\ell(u_x)$. Add the two dimensions.
\end{proof}

\section{Frobenius representatives of almost all arithmetic cosets}\label{selection}
Let $\Omega\subset\Zh$ consist of the elements $a$ with $a_r\ne0$ at every rational prime $r$ and with infinitely many prime divisors $r\mid a$ in every invertible residue class $c$ modulo every integer $m\geq1$. This set has measure one. Indeed, each prime-adic coordinate is nonzero almost surely. Divisibility by distinct primes gives independent events of probability $1/r$ under Haar measure. The reciprocal primes in any reduced residue class have divergent sum, by Dirichlet's theorem in its usual analytic form. The second Borel--Cantelli lemma (independent events with divergent sum of probabilities occur infinitely often almost surely) gives the property. There are only countably many $m,c$.

We use finite-field Chebotarev in the following form. Let $Q'$ be a finite quotient of $\Gamma$. Its quotient by the image of $\Gamma_g$ is cyclic since it is a quotient of $\Zh$. We call it the constant-field quotient. If its order is $m'$, then $\deg$ identifies it with $\Z/m'\Z$. For a conjugacy class in $Q'$, every sufficiently large integer $d$ congruent to its image modulo $m'$ occurs as the degree of a closed point with that Frobenius class. Entin gives the rational-point estimate in Theorem~3 and describes the constant-field quotient in equation \textup{(4.1)} \cite[Section~4]{Entin}. We give the argument here to explain the constant-field congruence and the passage to a closed point of degree $d$.

Let $Y'\to X$ be the finite étale Galois cover corresponding to $Q'$ and choose a connected component $Y_0$ of $Y'\times_k\bar k$. Choose a representative $g$ of the prescribed conjugacy class. Write $\Frob_{q^d}$ for the action of $z\mapsto z^{q^d}$ on $\bar k$-points. Use the right action of $Q'$ by deck transformations, with the convention that for a geometric point $y$ above an $\F_{q^d}$-point the relation $\Frob_{q^d}(y)=y\cdot g$ records $g$ as an arithmetic Frobenius representative. The components of $Y'\times_k\bar k$ correspond to the cosets of the image of $\Gamma_g$ in $Q'$. On them $g$ acts through its image in $\Z/m'\Z$, and $\Frob_{q^d}$ acts through $d\bmod m'$. The congruence ensures that $y\mapsto\Frob_{q^d}(y)\cdot g^{-1}$ preserves $Y_0$. This twisted action gives the required descent to $\F_{q^d}$. Indeed, take an integer $b_0$ divisible by $m'$ and the order of $g$. The component is defined over $\F_{q^{db_0}}$, and the $b_0$-th iterate of the twisted action equals the ordinary $q^{db_0}$-power Frobenius because the deck action is defined over $k$. On the model over $\F_{q^{db_0}}$ this iterate is the identity. Thus the twisted action lifts the cyclic Galois action on $\F_{q^{db_0}}$ and satisfies its order relation, giving a descent datum along $\F_{q^{db_0}}/\F_{q^d}$. The descended variety is geometrically integral and maps finitely to $X\times_k\F_{q^d}$. Its $\F_{q^d}$-points lie above points for which the arithmetic Frobenius over $\F_{q^d}$ belongs to the prescribed class.

For uniformity, take finitely many generators of the coordinate ring of the affine cover $Y'$ and all their translates by $Q'$. They give a closed embedding into a fixed affine space in which the deck action permutes the coordinates. The twisted descent also descends this ambient affine space, since its descent datum is linear on the vector space of coordinates. Let $Y_d$ be the descended variety in this affine space and let $\overline Y_d$ be its projective closure. The closure is geometrically integral of dimension $s=\dim X>0$, with fixed ambient dimension and bounded degree because the embedding over $\bar k$ identifies with the original embedding of $Y_0$. The boundary $\overline Y_d\setminus Y_d$ is cut out by the hyperplane at infinity, so it has dimension at most $s-1$ and bounded cumulative degree by B\'ezout. Applying the point bound of \cite[Theorem~2.1 and Proposition~2.3]{LR} on the standard affine charts gives $O(q^{d(s-1)})$ boundary points over $\F_{q^d}$, uniformly in $d$. Lang--Weil applied to $\overline Y_d$ and subtraction of these boundary points give
\[
 \abs{Y_d(\F_{q^d})}=q^{ds}+O(q^{d(s-1/2)})
\]
with an error constant independent of $d$ \cite{LW}.

Each proper divisor $j$ of $d$ is at most $d/2$, and $\abs{X(\F_{q^j})}=O(q^{js})$ with a fixed constant. Since the cover has fixed degree, at most $O(dq^{ds/2})$ of the descended points lie above the union of these sets. For large $d$ there is a point left whose image has residue degree $d$, giving the claimed arithmetic Frobenius class.

\begin{proposition}\label{select}
For each $u\in P$ with $a=\deg u\in\Omega$, there are a closed point $x$ and $b\in\Zh$ such that, for a choice of Frobenius representative,
\begin{equation}\label{selectioneq}
 u=(\Frob_x\bmod N)^b,\qquad b\equiv1\pmod{n!},\qquad
 \dim F(\rho_\ell(\Frob_x))=R_\ell(u)
\end{equation}
for every retained coefficient prime $\ell$.
\end{proposition}
\begin{proof}
Choose $\ell_0$ attaining the maximum $R=\max_\ell R_\ell(u)$. Lemma~\ref{local} gives a lift $w$ satisfying $\ch(\rho_{\ell_0}(w)^{m_0})\notin Z_R$. This condition is open in the profinite topology because the characteristic-polynomial map is continuous for the $\ell_0$-adic topology and $Z_R$ is Zariski closed, hence also $\ell_0$-adically closed. Choose an open normal subgroup of $P$ meeting the finite kernel $C$ in \eqref{P} trivially, and let $Q_0$ be the corresponding finite quotient. Then $P\to Q_0\times\Zh$ is injective. Choose an open normal subgroup $U'$ in the kernel of $\Gamma\to Q_0$ such that every element of $wU'$ satisfies the open condition. Let $Q'=\Gamma/U'$ and write $m'$ for the order of its constant-field quotient.

Choose an integer $M$ divisible by $m'$, $\abs{Q_0}$ and $n!$. Put $D=\prod_{r\mid M}r^{v_r(a_r)}$. The quotient $a/D\in\Zh$ is a unit modulo $M$. By the property of $\Omega$ there are arbitrarily large primes $r\mid a$ with $r\equiv a/D\pmod M$. They do not divide $M$. Put $d=Dr$ and $b=a/d\in\Zh$. Then $d\equiv a\pmod M$ and $b\equiv1\pmod M$, as follows by first dividing by $D$ in $\Zh$ and then using invertibility of $r$ modulo $M$. Fixed-degree Chebotarev supplies a point $x$ of degree $d$ with Frobenius in the conjugacy class of the image of $w$ in $Q'$. Conjugate its representative to map to that image. Its $b$-th power has degree $a$ and the same image as $u$ in $Q_0$; injectivity gives equality in $P$.

By \eqref{exception} its Frobenius torus at $\ell_0$ has dimension at least $R$. The characteristic polynomial of Frobenius at $x$ is independent of $\ell$, hence the rank of its group of eigenvalues modulo roots of unity, i.e. the torus dimension, is the same for all $\ell$. The action of a based-root-datum automorphism is a permutation of at most $n$ simple roots, so its order divides $n!$. Since $b\equiv1\pmod{n!}$, the outer automorphisms induced by $u$ and $u_x$ coincide at every prime. Lemma~\ref{upperrank} now gives
\[
 R\leq\dim F(\rho_\ell(\Frob_x))\leq R_\ell(u_x)=R_\ell(u)\leq R.
\]
All are equalities, as asserted.
\end{proof}

\section{Specialization and the proof for one automorphism}\label{lowerproof}
Fix $u,x,b$ from Proposition~\ref{select}. Put $f_\ell=\rho_\ell(\Frob_x)$ and write $\bar f_\ell$ for its reduction modulo $\ell$. Let $F_\ell=F(f_\ell)$ and $S_\ell=(F_\ell\cap H_\ell)^\circ$. The equality of ranks in \eqref{selectioneq}, together with the proof of Lemma~\ref{upperrank}, gives
\begin{equation}\label{rankS}
 \dim S_\ell=r_\ell(u),
\end{equation}
so $S_\ell$ is a maximal torus in $C_{H_\ell}(f_\ell)^\circ$. Conjugating a stable Borel--torus pair by the connected centralizer if necessary, Lemma~\ref{regular} implies that $T_{\ell,x}=C_{H_\ell}(S_\ell)$ is a maximal torus of $H_\ell$, is $f_\ell$-stable, and admits an $f_\ell$-stable positive root system.

\begin{lemma}\label{specialize}
Let $L_x$ be the splitting field over $\Q$ of the Frobenius polynomial at $x$. A rational prime $\ell$ splits completely in $L_x$ if each completion of $L_x$ at a place above $\ell$ is $\Q_\ell$. For all sufficiently large primes $\ell$ splitting completely in $L_x$, the reduction $\bar f_\ell^b$ of $f_\ell^b$ is semisimple and has a stable Borel--torus pair in $\mathsf H_\ell$ over $\overline{\F}_\ell$ whose connected fixed torus is split over $\F_\ell$.
\end{lemma}
\begin{proof}
Exclude the finitely many primes at which a difference of distinct eigenvalues of Frobenius is not a unit. At a completely split prime choose a place of $L_x$ above $\ell$ to view the eigenvalues in $\Z_\ell^\times$. Index the distinct eigenvalues by $\alpha_i$. The projector $e_i$ onto the $\alpha_i$-eigenspace along the other eigenspaces is
\[
 e_i=\prod_{j\ne i}\frac{f_\ell-\alpha_j I}{\alpha_i-\alpha_j}.
\]
Their denominators are units, so they preserve the Tate lattice, which splits into their free images. Frobenius is scalar on each image, hence diagonalizable integrally, even if an eigenvalue occurs with multiplicity. The subtori $F_\ell$ and $S_\ell$ are contained in the resulting diagonal split torus. The schematic closure $\Scal_\ell$ of $S_\ell$ is a split torus scheme. Indeed, the characters of the diagonal torus trivial on $S_\ell$ form a saturated sublattice, and their monomial equations define a split torus over $\Z_\ell$ with generic fiber $S_\ell$. It lies in $\Hcal_\ell$ by schematic closure.

The centralizer $\Tcal_\ell=C_{\Hcal_\ell}(\Scal_\ell)$ is smooth and commutes with base change by \cite[Lemma~2.2.4]{Conrad}. Its geometric fibers are connected reductive by the centralizer theorem for a torus in a connected reductive group over a field. The generic fiber is $T_{\ell,x}$, a maximal torus of $H_\ell$. Smoothness along the identity section gives the same relative dimension in the two fibers. Over the algebraic closure of the special field, any maximal torus of $\mathsf H_\ell$ containing the special fiber of $\Scal_\ell$ lies inside the special centralizer. That maximal torus has dimension $\rk H_\ell$ because the rank of the semisimple group scheme $\Hcal_\ell$ is constant. Hence it has the same dimension as the special centralizer. Connectedness gives equality, so $\Tcal_\ell$ is a maximal torus of $\Hcal_\ell$ over $\Z_\ell$.

Conjugation by $f_\ell$ preserves $\Hcal_\ell$ and fixes the diagonal torus $\Scal_\ell$ pointwise, so it normalizes $\Tcal_\ell$. Work over the strict henselization of $\Z_\ell$, the union of the rings of integers of the finite unramified extensions of $\Q_\ell$ in a fixed algebraic closure. In each of these extensions $\ell$ still generates the maximal ideal of the ring of integers. The union has residue field $\overline{\F}_\ell$ and $\Tcal_\ell$ splits over it. The character and cocharacter lattices of this split torus identify those of the two geometric fibers with the same paired lattices. The action of $\Tcal_\ell$ on $\operatorname{Lie}(\Hcal_\ell)$ induced by conjugation decomposes this module into its weight spaces. Each root space is a rank-one direct summand. These summands specialize to the root spaces of the special fiber. The relative coroot $\Gm\to\Tcal_\ell$ attached to each root restricts to its coroot in both fibers \cite[Theorem~4.2.6 and Definition~5.1.1]{Conrad}. Thus the two geometric fibers have the same root datum under these identifications. Conjugation by $f_\ell$ on the split torus over the strict henselization is a single lattice automorphism, inducing the same permutation of roots and coroots in both fibers.

The $f_\ell$-stable positive root system in the generic fiber gives a positive root system in the special fiber under this identification. The Borel subgroup determined by it and the special maximal torus is stable under $\bar f_\ell$. The simple roots agree as well, so the entire action on the based root datum is preserved. Its order divides $n!$, and the action of $\bar f_\ell^b$ on the datum is the same because $b\equiv1\pmod{n!}$.

Write $\theta$ for this action on the character lattice $X^*$ of the special maximal torus and $m$ for its order. The fixed subgroup is cut out by the requirement that the characters $\theta(x)-x$ for $x\in X^*$ take the value one. Its character group is therefore $X^*/(\theta-1)X^*$. If the class of $x\in X^*$ is torsion, some nonzero multiple of $x$ lies in $(\theta-1)X^*$. The sum $\sum_{i=0}^{m-1}\theta^i x$ then vanishes in the torsion-free lattice $X^*$, and its class is $m[x]$. Thus the torsion in the character group is killed by $m$. For $\ell>n$, the order $m$ is prime to $\ell$, so the connected fixed subgroup is a torus. Its dimension is the dimension of the invariant subspace on the rational cocharacter lattice, namely $r_\ell(u)$. This torus contains the special fiber of $\Scal_\ell$, which has the same dimension by \eqref{rankS}. They are equal, hence the fixed torus is split over $\F_\ell$. Finally $\bar f_\ell^b$ is semisimple because it is diagonal in the reduction of the integral eigenbasis.
\end{proof}

Assume first $H_\ell$ has positive rank (independent of $\ell$). Let $D_0$ be from Lemma~\ref{lowercount}. Take a finite Galois number field $L'_x$ containing $L_x$, the $D_0$-th roots of unity, and a $D_0$-th root of every Frobenius eigenvalue at $x$. The rational primes splitting completely in $L'_x$ have positive limiting proportion among the primes by number-field Chebotarev, and their reciprocal sum diverges. Let $\mathcal P_x$ be the set of those primes after discarding the finite exceptions for Lemma~\ref{specialize}. Every eigenvalue of $\bar f_\ell^b$ is then a $D_0$-th power in $\F_\ell^\times$ because this holds for $\bar f_\ell$ and taking a profinite power in a finite cyclic group preserves that property. Applying Lemma~\ref{lowercount} and \eqref{plus}, we obtain a constant $c_1>0$ independent of $\ell$ and $u$ such that
\begin{equation}\label{beta}
 \frac{\abs{\{h\in J_\ell:\det(I-\bar f_\ell^b h)=0\}}}{\abs{J_\ell}}\geq c_1/\ell\qquad(\ell\in\mathcal P_x).
\end{equation}
Here the bounded index of $\mathsf H_\ell(\F_\ell)^+$ in $J_\ell$ changes the constant only. Since $\Frob_x^b$ maps to $u$, the left side is the conditional probability on that coset of the event $E_\ell=\{\gamma\in\Gamma:\det(I-\bar\rho_\ell(\gamma))=0\}$. For every $u$ with degree in $\Omega$, the sum of these conditional probabilities is infinite by \eqref{beta}. Write $\limsup_\ell E_\ell=\bigcap_{j\geq1}\bigcup_{\ell\geq j}E_\ell$ for the event of belonging to infinitely many of the $E_\ell$. Conditional independence in Proposition~\ref{geom}(3) and the second Borel--Cantelli lemma give conditional probability one for this event. Quotient integration over $P$ gives
\begin{equation}\label{one}
 \mu_\Gamma(\limsup_\ell E_\ell)=1.
\end{equation}
The closed point and the set of splitting primes may depend on $u$. The argument uses their existence to show divergence of a sum of conditional probabilities, each of which is a locally constant function of $u$. Pullback along $G_K\to\Gamma$ proves (a) for the fixed variety.

\subsection*{The case of trivial connected geometric group}
If the common rank is zero, all $H_\ell$ are trivial and all retained representations factor through $P$. Proposition~\ref{select} still applies (or one can omit its rank condition). Put $a=\deg u$ and $d=[\kappa(x):k]$. Taking degrees in \eqref{selectioneq} gives $b=a/d$, which is divisible by infinitely many primes because $a\in\Omega$ and $d$ is a positive integer. For a positive-dimensional abelian variety $B/\F_Q$ with Frobenius eigenvalues $\alpha_i$, write $\F_{Q^r}$ for the degree-$r$ extension of $\F_Q$ inside its algebraic closure and set
\[
 N_r=\abs{B(\F_{Q^r})}=\prod_i(1-\alpha_i^r).
\]
For any fixed prime $\ell$ (including $p$), the valuation $v_\ell(N_r)$ equals $v_\ell(N_1)$ for all sufficiently large prime integers $r$. To see this, work in a finite extension of $\Q_\ell$ containing the eigenvalues. If the reduction of an eigenvalue is zero, both factors are units. If it is nonzero and not one, its finite order in the residue field cannot divide a sufficiently large prime $r$. If it is one, the ratio $(1-\alpha_i^r)/(1-\alpha_i)=1+\alpha_i+\cdots+\alpha_i^{r-1}$ reduces to the nonzero element $r\bmod\ell$. This proves equality of valuations by multiplying. On the other hand $N_r\geq (Q^{r/2}-1)^{2\dim B}$ tends to infinity. Thus over any infinite set of prime integers $r$ the numbers $N_r$ have infinitely many distinct prime divisors; otherwise their valuations would make them eventually constant. If $r\mid b$, every point of $B(\F_{Q^r})$ is fixed by the $b$-th profinite power of its Frobenius. Hence infinitely many distinct primes, even after omitting $p$, occur in the torsion fixed by that power.

Apply this to the fiber $B=\Acal_x$ of $\Acal$ over $\kappa(x)$. For $\ell\ne p$, the kernels $\Acal[\ell^j]$ of multiplication by $\ell^j$ on $\Acal$ are finite étale. They identify the action of $\Frob_x$ on the generic $\ell^j$-torsion with arithmetic Frobenius on the fiber's $\ell^j$-torsion, using compatible base points. This proves (a) in rank zero, which includes varieties that become isomorphic over a finite extension of $K$ to a variety defined over a finite field. The same finite-field argument proves (a) directly if $K$ itself is finite: a Haar-distributed degree in $\Zh$ is divisible by infinitely many prime integers almost surely.

\section{Reduction to powers of a fixed Frobenius}\label{power}
For (b) we fix one closed point. A vector fixed by an automorphism is fixed by every positive integer power of it, so we bound the probability of the events defined using those powers, with respect to the original distribution of the automorphisms.

Fix any closed point $x\in X$ and choose a Frobenius representative $F=\Frob_x$. Put $m_1=n!$ and define $f=F^{m_1}$. By Proposition~\ref{geom}(5), conjugation by $\bar\rho_\ell(F)$ acts on the semisimple group $\mathsf H_\ell$. Its outer automorphism class has order dividing $m_1$ by the description in terms of permutations of simple roots. Thus the image $\bar f_\ell=\bar\rho_\ell(f)$ induces an inner automorphism of $\mathsf H_\ell$ over $\overline\F_\ell$. Put $d=\deg f=m_1[\kappa(x):k]>0$, and write $\widetilde f$ for the image of $f$ in $P$.

\begin{lemma}\label{powlemma}
There is a positive integer $M$ divisible by $m_1$ and $d$ such that for every $u\in P$,
\begin{equation}\label{powerrel}
 u^M=\widetilde f^{\,b(u)},\qquad b(u)=c\deg u,\qquad c=M/d\in\Z_{>0}.
\end{equation}
\end{lemma}
\begin{proof}
Let $P_0$ be the closed procyclic group generated by $\widetilde f$. The map $\Zh\to P_0$ given by profinite exponentiation is injective, since its composition with the degree map is multiplication by $d$, which is injective on $\Zh$. Its degree image is $d\Zh$. As the degree map on $P$ has finite kernel, $P_0$ has finite index (at most $d\abs C$) and is open. Its normal core $P_1$, the intersection of its finitely many conjugates, is open and normal. The exponent of a finite group is the least common multiple of its element orders. Choose $M$ divisible by the exponent of $P/P_1$ and by $d$ and $m_1$. Then $u^M$ belongs to $P_0$ and equals $\widetilde f^b$ for a unique $b\in\Zh$. Equality of degrees gives $db=M\deg u$, proving \eqref{powerrel}.
\end{proof}

For $u\in P$ choose a lift $s_u\in\Gamma$ and write $t=\bar\rho_\ell(s_u)$. By \eqref{powerrel}, $t^M\in \bar f_\ell^{b(u)}J_\ell$. Since $t$ normalizes $\mathsf H_\ell$ and $J_\ell\subset\mathsf H_\ell(\F_\ell)$, it follows by expanding the product that
\begin{equation}\label{algebraiccoset}
 (th)^M\in \bar f_\ell^{b(u)}\mathsf H_\ell(\overline\F_\ell)
 \quad(h\in\mathsf H_\ell(\overline\F_\ell)).
\end{equation}
The inclusion on all geometric points of $\mathsf H_\ell$ permits the polynomial argument below.

\section{Determinants on common composition factors}\label{constituents}
At a retained prime $\ell$ write $k_\ell=\overline{\F}_\ell$ and $H=\mathsf H_\ell\times_{\F_\ell} k_\ell$. A composition series is a strictly increasing chain of invariant subspaces with irreducible successive quotients, called composition factors or constituents. For the action of the group generated by $H(k_\ell)$ and $\bar f_\ell$, choose a composition series
\begin{equation}\label{series}
 0=L_0\subset L_1\subset\cdots\subset L_{m_\ell}=V_\ell\otimes_{\F_\ell} k_\ell,
 \qquad W_{\ell,j}=L_j/L_{j-1}\quad (1\leq j\leq m_\ell).
\end{equation}
Such a chain exists by finite dimensionality, with $m_\ell\leq n$. It is fixed for this prime, independently of the random automorphisms and cosets. Every element of $\bar f_\ell^b H(k_\ell)$ preserves it for all $b\in\Zh$. For an element $g$ preserving the chain, write $g|W_{\ell,j}$ for its induced action on $W_{\ell,j}$.

\begin{lemma}\label{irreducible}
The spaces $W_{\ell,j}$ are irreducible under $H(k_\ell)$. If $\delta_{\ell,j}=\det(\bar f_\ell|W_{\ell,j})$, then for every $g\in \bar f_\ell^bH(k_\ell)$ one has
\begin{equation}\label{detvalue}
 \det(g|W_{\ell,j})=\delta_{\ell,j}^{\,b}.
\end{equation}
There is a finite set $\Delta$ of nonzero algebraic integers in a fixed number field $L$. No element of $\Delta$ is a root of unity, and every $\delta_{\ell,j}$ is the reduction of an element of $\Delta$ at a prime above $\ell$.
\end{lemma}
\begin{proof}
There is an $h_0\in H(k_\ell)$ such that $h_0^{-1}\bar f_\ell$ centralizes $H$, because the automorphism induced by $\bar f_\ell$ is inner. The matrix $h_0^{-1}\bar f_\ell$ also commutes with $\bar f_\ell=h_0(h_0^{-1}\bar f_\ell)$. It therefore acts by a scalar on each irreducible quotient in \eqref{series}, by Schur's lemma over the algebraically closed field. An $H$-invariant subspace of a quotient is now also invariant under $\bar f_\ell$, proving irreducibility under $H$. The determinant of an algebraic representation of a connected semisimple group is trivial, because such a group has no nontrivial algebraic characters. This proves \eqref{detvalue}, including profinite powers since $\bar f_\ell$ has finite order.

Let $\alpha_1,\ldots,\alpha_n$ be the Frobenius eigenvalues at the fixed point $x$ from Section~\ref{power}, and let $L$ be the splitting field of the corresponding Frobenius polynomial over $\Q$. Since the characteristic polynomial is independent of $\ell$, the eigenvalues of $\bar f_\ell$ are reductions of the $\alpha_i^{m_1}$. Choose a basis adapted to \eqref{series}, meaning that its first $\dim L_j$ vectors span $L_j$ for each $j$. In this basis the action is block triangular. The quotient eigenvalues are therefore a selection of the original eigenvalues with each counted at most its original multiplicity. Thus we may take
\begin{equation}\label{Delta}
 \Delta=\left\{\prod_{i\in I}\alpha_i^{m_1}:
        \varnothing\ne I\subseteq\{1,\ldots,n\}\right\}.
\end{equation}
For each $\ell$ choose a prime ideal of the ring of integers of $L$ above $\ell$ and an embedding of its residue field in $k_\ell$. Reducing and using this embedding identifies the eigenvalue lists with their multiplicities. Every complex conjugate of an element of $\Delta$ has absolute value $\abs{\kappa(x)}^{m_1\abs I/2}>1$. In particular none is a root of unity. All are units at primes away from $p$.
\end{proof}

\begin{proposition}[Upper bound outside determinant exceptions]\label{uppercount}
For a retained prime $\ell$ and $u\in P$, let $t$ be the residual image of a lift of $u$. In the notation $\Pr_{h\in J_\ell}$, the variable $h$ is uniformly distributed in $J_\ell$. There is a constant $C_1$ independent of $\ell,u,j$ such that if $\delta_{\ell,j}^{b(u)}\ne1$ then
\begin{equation}\label{upperbound}
 \Pr_{h\in J_\ell}\bigl((th)^M|W_{\ell,j}\text{ has eigenvalue }1\bigr)
 \leq C_1/\ell.
\end{equation}
\end{proposition}
\begin{proof}
For every $h\in H(k_\ell)$, \eqref{algebraiccoset} shows that $(th)^M$ acts on the fixed quotient $W=W_{\ell,j}$. The function
\[
 h\longmapsto P_j(h)=\det(I-(th)^M|W)
\]
is the restriction of a polynomial in matrix coordinates of degree at most $Mn$: in a basis adapted to the chain \eqref{series} the quotient action is a diagonal block of the matrix power. This degree bound is independent of the basis and of $\ell$.

To prove nonvanishing, fix a pinning of $H$. The decomposition of algebraic automorphisms from Section~\ref{countlower} allows us to choose $h_1\in H(k_\ell)$ so that the automorphism induced by $th_1$ preserves the pinning \cite[Expos\'e XXIV, \S1]{SGA3}. Multiplication on the right is allowed because $t$ normalizes $H$. The order of this automorphism divides $n!$ and hence $M$. Therefore $a=(th_1)^M$ centralizes $H$. By \eqref{algebraiccoset} it preserves the fixed composition series. Schur's lemma and Lemma~\ref{irreducible} show that it acts on $W$ as a scalar $\lambda$. By \eqref{detvalue},
\[
 \lambda^{\dim W}=\delta_{\ell,j}^{b(u)}\ne1,
\]
so $\lambda\ne1$ and $P_j(h_1)\ne0$. We use the point $h_1$ only to prove nonvanishing on an algebraic group. We do not assert that it lies in the residual Galois image.

We use the following point bound over finite fields \cite[Theorem~2.1 and Proposition~2.3]{LR}. For any prime power $q_0$ and any nonempty algebraic set $Z\subseteq\mathbb A^v_{\overline{\F}_{q_0}}$ with geometric irreducible components $Z_i$, one has
\[
 \abs{Z(\overline{\F}_{q_0})\cap\F_{q_0}^{\,v}}
 \leq \sum_i\deg(Z_i)q_0^{\dim Z_i}
 \leq \left(\sum_i\deg Z_i\right)q_0^{\dim Z}.
\]
The bound concerns points with coordinates in $\F_{q_0}$ and allows equations over $\overline{\F}_{q_0}$. To see this directly, for each positive-dimensional irreducible component choose a coordinate nonconstant on it. Its slices at the $q_0$ values of this coordinate have dimension one less when nonempty. Their cumulative degrees are bounded by the degree of the component by B\'ezout's inequality. Induction on dimension starting from the degree bound in dimension zero gives the first inequality.

The group $H$ is geometrically irreducible. If it has positive dimension, the zero set of $P_j$ on $H$ has dimension at most $\dim H-1$ when it is nonempty. In the embedding with the inverse determinant coordinate its cumulative degree is bounded by the product of the degree of $H$ and the degree of $P_j$ by B\'ezout's inequality. Both degrees are bounded uniformly by Proposition~\ref{geom}(5) and the bound $Mn$ above. Taking $q_0=\ell$ in the displayed estimate gives $O(\ell^{\dim H-1})$ points in $\mathsf H_\ell(\F_\ell)$ with $P_j=0$. The group order formula and \eqref{plus} give $\abs{J_\ell}\gg\ell^{\dim H}$ uniformly, because the root data and the index are bounded. Dividing gives \eqref{upperbound}. If $H$ is trivial, nonvanishing on the one-point group gives \eqref{upperbound} directly.
\end{proof}

\section{Exceptional degrees and the proof for two automorphisms}\label{upperproof}
Write $\ord$ for multiplicative order, the least positive integer exponent giving one. For each retained prime $\ell$ and each index $j$ of a composition factor, let $b(u)$ be as in \eqref{powerrel} and define the exceptional set in $P$ by
\[
 B_{\ell,j}=\{u\in P:\delta_{\ell,j}^{b(u)}=1\},
 \qquad m_{\ell,j}=\ord(\delta_{\ell,j}).
\]
The powers of $\delta_{\ell,j}$ are taken in its finite cyclic group. The set $B_{\ell,j}$ consists of the elements $u$ with $m_{\ell,j}\mid b(u)$. It is measurable because this condition is determined by the image of $b(u)$ in $\Zh/m_{\ell,j}\Zh$.

\begin{lemma}\label{logbound}
There is a constant $c_2>0$ such that $m_{\ell,j}\geq c_2\log\ell$ for every retained prime and every $j$. In particular $\mu_P(B_{\ell,j})\ll1/\log\ell$ uniformly.
\end{lemma}
\begin{proof}
By Lemma~\ref{irreducible}, $\delta_{\ell,j}$ is the reduction of some $\delta\in\Delta$ at a place above $\ell$. Writing $m=m_{\ell,j}$, the nonzero algebraic integer $\delta^m-1$ has norm divisible by $\ell$. There is a constant $C_2>0$ uniform over the finite set $\Delta$ such that $\abs{N_{L/\Q}(\delta^m-1)}\leq\exp(C_2m)$, by bounding each conjugate at an embedding $\tau\colon L\hookrightarrow\mathbb C$ by $2\max(1,\abs{\tau(\delta)})^m$. Thus $\ell\leq\exp(C_2m)$. By \eqref{powerrel} and the uniform distribution of $\deg u$ in $\Zh$,
\[
 \mu_P(B_{\ell,j})=\Pr(m\mid c\deg u)
       =\gcd(m,c)/m\leq c/m.
\]
The assertion follows.
\end{proof}

For two elements $a_1,a_2\in\Zh$, the ideal $a_1\Zh+a_2\Zh$ consists of sums of their respective multiples in $\Zh$. Saying that their profinite greatest common divisor is a positive integer $D$ means that this ideal is $D\Zh$.
\begin{lemma}\label{gcd}
For independent Haar-distributed elements $a_1,a_2\in\Zh$, almost surely the ideal $a_1\Zh+a_2\Zh$ is $D\Zh$ for some ordinary positive integer $D$. The same holds if both elements are independent and uniformly distributed in $c\Zh$ for a fixed positive integer $c$.
\end{lemma}
\begin{proof}
Write $a_{i,r}$ for the $r$-adic coordinate of $a_i$. These coordinates are nonzero almost surely, simultaneously for both elements and all $r$. The probability that a prime $r$ divides both is $r^{-2}$. Since $\sum_r r^{-2}$ converges, the first Borel--Cantelli lemma (events with summable probabilities occur only finitely often almost surely) implies that only finitely many primes divide both. Therefore
\[
 D=\prod_r r^{\min(v_r(a_{1,r}),v_r(a_{2,r}))}
\]
is a positive ordinary integer, and the asserted ideal equality follows coordinate by coordinate in $\Zh=\prod_r\Z_r$. Multiplication by $c$ takes Haar measure on $\Zh$ to normalized Haar measure on $c\Zh$ and multiplies this generator by $c$.
\end{proof}

\begin{proposition}\label{doubleexception}
For almost every $(u_1,u_2)\in P^2$, there are only finitely many primes $\ell$ such that $u_1,u_2\in B_{\ell,j}$ for some common index $j$.
\end{proposition}
\begin{proof}
Put $b_i=b(u_i)=c\deg u_i$. The two variables are independent and each has normalized Haar distribution on $c\Zh$. By Lemma~\ref{gcd}, almost surely their generated ideal is $D\Zh$ for an ordinary positive integer $D$ depending on the pair. If both are exceptional on the same constituent, $m_{\ell,j}$ divides both $b_i$ and hence divides $D$. Equivalently $\delta_{\ell,j}^D=1$. By Lemma~\ref{irreducible}, this implies that $\ell$ divides one of the finitely many nonzero rational integers $N_{L/\Q}(\delta^D-1)$, $\delta\in\Delta$. Only finitely many such primes exist for this pair. Notice that a uniform bound in the pair is neither claimed nor needed.
\end{proof}

\begin{theorem}\label{two}
For the abelian variety $A/K$ fixed in Section~\ref{inputs}, for almost every $(\sigma_1,\sigma_2)\in G_K^2$ the group $A(\bar K^{(\sigma_1,\sigma_2)})[\ell]$ is zero for all but finitely many primes $\ell$.
\end{theorem}
\begin{proof}
It suffices to work in $\Gamma^2$ and at the retained primes. Let $\gamma_1,\gamma_2$ be independent Haar-distributed elements of $\Gamma$ with images $u_1,u_2$ in $P$. Suppose there is a common nonzero fixed vector $v\in V_\ell$ for the two residual matrices. It is fixed by their $M$-th powers. By \eqref{algebraiccoset}, both powers preserve the same series \eqref{series}. Taking the smallest $j$ with $v\otimes1\in L_j$, we obtain a nonzero common fixed vector in the quotient $W_{\ell,j}$. In particular, both powers have eigenvalue one on the \emph{same} constituent. The common index is crucial; separate eigenvalue-one conditions on different constituents would not give Proposition~\ref{doubleexception}.

For a given index $j$, if neither coset belongs to $B_{\ell,j}$, conditional independence of the two geometric coordinates and Proposition~\ref{uppercount} bound the probability of the two eigenvalue-one conditions by $C_1^2/\ell^2$. Integrating and allowing at most $n$ indices bounds the unconditional probability of this case by $nC_1^2/\ell^2$.

If exactly one coset belongs to $B_{\ell,j}$, use the trivial probability bound one on that coset and the estimate $C_1/\ell$ on the other. Independence of the two quotient variables and Lemma~\ref{logbound} bound the unconditional probability of this case, allowing both orders and all indices, by $O(1/(\ell\log\ell))$. Both series of bounds converge over rational primes. To see convergence of the second, write $\pi(y)$ for the number of primes at most $y$. The bound $\pi(y)=O(y/\log y)$ and partial summation give
\[
 \sum_{\ell\text{ prime}}\frac{1}{\ell\log\ell}<\infty.
\]
Thus the first Borel--Cantelli lemma shows that these two cases occur at only finitely many primes almost surely.

The case of two exceptions on the same constituent uses the almost-sure finiteness in Proposition~\ref{doubleexception}. For almost every pair of quotient values there is an ordinary integer $D>0$ as in Lemma~\ref{gcd}. Every prime with a double exception for that pair divides one of the finitely many fixed integers $\abs{N_{L/\Q}(\delta^D-1)}$, $\delta\in\Delta$. In particular
\[
 \mu_{P^2}\!\left(\limsup_\ell\,
       \bigcup_{j=1}^{m_\ell} (B_{\ell,j}\times B_{\ell,j})\right)=0.
\]
This vanishing follows from finiteness for almost every pair. The summability argument above applies to the first two cases.

Every prime admitting a common fixed vector occurs in one of the three cases for some index $j$. Therefore for almost every pair only finitely many primes admit such a vector. Pullback along the surjection $G_K^2\to\Gamma^2$ proves the theorem.
\end{proof}

For $e>2$ the group of points fixed by all $e$ automorphisms is contained in the group fixed by the first two; thus Theorem~\ref{two} proves (b) for every $e\geq2$. If $K$ is finite, $G_K=\Zh$ and Lemma~\ref{gcd} shows that the fixed field of two random automorphisms is almost surely a finite field (the closed subgroup they generate is $D\Zh$). This proves (b) in that case as well, without the geometric input. The argument above for infinite $K$ also allows trivial geometric monodromy, without any separate estimate on the order of the scalar subgroups of the arithmetic image.

\section{Primary torsion and simultaneous descent}\label{descent}
\begin{proof}[Proof of Theorem~\ref{main}]
First fix a positive-dimensional abelian variety $A/K$. In positive characteristic, Section~\ref{lowerproof} proves (a), and Theorem~\ref{two} together with the subsequent argument in Section~\ref{upperproof} proves (b) for every $e\geq2$, including finite $K$. In characteristic zero, Jarden--Petersen prove (a) \cite{JP} and Jacobson--Jarden prove (b) \cite{JJ01}.

By the main theorem of Jacobson--Jarden \cite{JJ01}, for each finitely generated field $K$, abelian variety $A/K$, and integer $e\geq1$, the group $A(\bar K^{\boldsymbol{\sigma}})[\ell^\infty]$ is finite almost surely for every prime $\ell$. This includes $\ell=p$ in positive characteristic. Intersecting countably many full-measure sets, this holds for every prime at once. For $e\geq2$, the finite-prime result just proved and the decomposition of an abelian torsion group into its primary subgroups show that
\[
 A(\bar K^{\boldsymbol{\sigma}})_{\rm tor}
 =\bigoplus_\ell A(\bar K^{\boldsymbol{\sigma}})[\ell^\infty]
\]
is finite almost surely because only finitely many summands are nonzero and each is finite. For $e=1$, assertion (a) gives infinitely many nonzero primary subgroups, so the torsion subgroup is infinite almost surely.

We finish by spelling out the quantifiers in Theorem~\ref{main}. The field $K$ and its algebraic closure are countable. There are thus only countably many finite intermediate extensions $L/K$ in $\bar K$, and only countably many abelian varieties over each $L$ up to isomorphism (they are given by finite data). For a finite intermediate field $L$, write $G_L=\operatorname{Aut}(\bar K/L)$ for its absolute Galois group. It is open in $G_K$ even when $L/K$ is inseparable. Indeed $L$ is purely inseparable over $L\cap K^{\rm sep}$, and automorphisms fixing $L\cap K^{\rm sep}$ fix the purely inseparable elements uniquely. For each pair $(L,B)$ with $\dim B>0$ and each $e$, the result for $B/L$ gives a null exceptional set in $G_L^e$. The normalized Haar measure of $G_L^e$ is proportional to the restriction of the Haar measure of $G_K^e$. Each exceptional set therefore has measure zero also in $G_K^e$.

Take the countable union of these null sets. For any tuple outside it and any abelian variety $A/\bar K^{\boldsymbol{\sigma}}$, finite presentation descends $A$ and its group structure to an abelian variety $B$ over a finite intermediate extension $L\subset \bar K^{\boldsymbol{\sigma}}$. Properness, smoothness and the abelian-variety properties descend after enlarging the finite field of definition if necessary. The tuple lies in $G_L^e$, and $A$ and $B$ have identical groups of points over $\bar K^{\boldsymbol{\sigma}}$. Thus the assertions for $B/L$ apply to $A$. This proves Theorem~\ref{main}, with the simultaneous quantifier exactly as in Conjecture 21.13.2.
\end{proof}

\end{document}